\documentclass[reqno]{amsart}

\pdfoutput=1

\usepackage[alphabetic]{amsrefs}
\usepackage{amsmath}
\usepackage{amsfonts}
\usepackage{amssymb}
\usepackage{enumerate}
\usepackage{amstext}
\usepackage{amsbsy}
\usepackage{amsopn}
\usepackage{amsthm}
\usepackage{mathtools}
\usepackage{mathrsfs}
\usepackage{amsxtra}
\usepackage{upref}
\usepackage[pdftex]{color}
\usepackage{tikz}
\usepackage{float}
\usepackage[hidelinks]{hyperref}
\usepackage[english]{babel}

\hypersetup{
  pdftitle={A transitive three-dimensional flow with two ergodic measures of maximal entropy},
  pdfauthor={Victor Janeiro, Yuri Lima}
}

\newtheorem{theorem}{Theorem}

\newtheorem{ltheorem}{Theorem}

\newtheorem{lemma}[theorem]{Lemma}
\newtheorem{proposition}[theorem]{Proposition}

\theoremstyle{definition}

\theoremstyle{remark}

\numberwithin{equation}{section}
\numberwithin{theorem}{section}
\newcommand{\abs}[1]{\lvert#1\rvert}

\newcommand{\h}{\widehat}

\newcommand{\ve}{\varepsilon}

\newcommand{\vf}{\varphi}

\newcommand{\R}{\mathbb{R}}

\newcommand{\Z}{\mathbb{Z}}

\newcommand{\htop}{h_{\rm top}}

\newcommand{\T}{\mathbb T}
\newcommand{\dist}{\operatorname{dist}}

\newcommand{\flow}{\varphi}
\newcommand{\Ki}[1]{\widehat K_{#1}}

\begin{document}

\title[A transitive flow with two ergodic MMEs]
{A transitive three dimensional flow with two ergodic measures of maximal entropy}

\author{Victor Janeiro}
\address{Departamento de Matemática, Instituto de Ciências Exatas,
Universidade Federal de Minas Gerais, Av.\ Antônio Carlos, 6627,
31270-901 Belo Horizonte, MG, Brazil}
\email{victorgjaneiro@gmail.com}

\author{Yuri Lima}
\address{Instituto de Matemática e Estatística, Universidade de São Paulo,
Rua do Matão, 1010, 05508-090 São Paulo, SP, Brazil}
\email{yurilima@gmail.com}

\date{\today}

\begin{abstract}
This paper constructs a transitive $C^\infty$ flow with positive speed on a closed three dimensional smooth Riemannian manifold with exactly two ergodic measures of maximal entropy.
\end{abstract}

\maketitle
\vspace{-14pt}

\section{Introduction}\label{sec:base}

Given a smooth dynamical system, a {\em measure of maximal entropy} (MME)
is an invariant Borel probability measure that maximizes the metric entropy
among all such measures. By the variational principle, this maximum equals the topological entropy
of the system. Therefore, a MME is an invariant measure that captures the full complexity of the system.

Understanding when such an MME exists and when it is unique is a topic of research with many
developments in recent years. An MME always exists when the dynamics is $C^\infty$ \cite{New89}. 
Buzzi, Crovisier and Sarig proved that a transitive $C^\infty$ diffeomorphism on 
a closed surface with positive topological entropy has a unique MME \cite{BCS}.
This article shows that the analogous result for three dimensional flows is not true.

\begin{ltheorem}\label{thm:main}
There is a transitive $C^\infty$ nonsingular flow $\flow$ on a $C^\infty$ closed
three dimensional Riemannian manifold possessing exactly two ergodic measures of maximal entropy.
Each MME is supported on a hyperbolic set $\Ki{}$ and 
$\flow|_{\Ki{}}$ is conjugate to the unit suspension of the full shift
on two symbols.
\end{ltheorem}

Recall that a flow is nonsingular if it has positive speed at every point.
For transitive nonsingular flows in this setting, Lima, Obata and
Poletti proved that if $\flow$ has a Birkhoff section then it has a unique MME  \cite{LOP}.
In particular, the flow constructed in Theorem \ref{thm:main} does not possess a Birkhoff section.
We also mention that general $C^\infty$ flows with positive topological entropy in dimension three have at most finitely many MMEs \cite{Zang,BCLLY,Li-Liu}.
Similar results hold for flows in higher dimension 
\cite{LMN,BCLLY,Li-Liu}.

The proof consists on a modification of the vertical flow on a unit constant suspension of a toral automorphism $f$. 
Let $\Sigma:=\mathbb T^2\times\{0\}$ be the basis of the suspension space.
We fix two
horseshoes of $f$ with entropy $\log 2$. Above these horseshoes, no modification is made, hence
their MMEs lift to $\flow$-invariant measures
with metric entropy equal to $\log 2$. We then fix isolating neighborhoods of these horseshoes and modify the vector field 
above their complements using finitely many {\em Wilson plugs}, so that every other trajectory near the horseshoes hits at least one plug.
These plugs, first introduced in \cite{Wilson},
are local modifications 
of the vertical flow on a small domain so that trajectories hitting the domain become of two types:
\begin{enumerate}[$\circ$]
\item some horizontal periodic trajectories appear inside the domain.
\item the remaining trajectories enter the domain vertically, then become almost horizontal, winding around two periodic orbits
for a long period of time. Their horizontal exit position is exactly the same as the entry one.
\end{enumerate}
See Figure \ref{fig:orbit}. Here, we use the presentation of 
\cite{HR}.
We thus get a dichotomy for the first return map to $\Sigma$. If $x\in\Sigma$ is below a created
periodic orbit $\mathcal O$, then $\flow^t(x)\to \mathcal O$ as $t\to+\infty$ and its orbit never returns to $\Sigma$ in the future. Otherwise, the first return of $x$ 
is precisely $f(x)$.

To control the entropy of the other invariant measures, the Wilson plugs are constructed in a way that,
after visiting an isolating neighborhood
for exactly $n$ iterates, the time spent inside a Wilson plug is at least ${\rm const}\times n$, for a large constant.
This implies that the average return time of any other $f$-invariant probability measure is large, and so by the Abramov formula
the entropy of its lifted measure is smaller than $\log 2$.

Transitivity follows from the transitivity of $f$, since the created horizontal periodic orbits form a small set (zero volume). 

\subsection{AI disclosure}

We initially believed that each flow in the setting of this paper had a
unique MME. We had difficulty implementing our strategy for proving
uniqueness and asked help from ChatGPT (OpenAI). This manuscript grew
out of that discussion. Our names appear on the paper solely as a
formality, we claim no ownership of any of the ideas presented here, but we
take responsibility for the correctness of the mathematics, the accuracy
of the references, and the final content of the manuscript. This manuscript will later be merged into 
another one.

\subsection{Preliminaries}\label{sec:preliminaries}

Let $\T^2=\R^2/\Z^2$ be the two torus. For $A=\left[\begin{smallmatrix}2&1\\1&1\end{smallmatrix}\right]$, 
the points $p_1=0$ and $p_2=(1/2,0)$ are fixed by $A^3$. We let
$N$ be a large multiple of three, and consider $f=A^N$.
Then $p_1,p_2$ are fixed by $f$. We represent a neighborhood
of $p_i$ in unstable and stable coordinates $(u,s)$ such that
$p_i=(0,0)$. In these coordinates, let $Q_i=I^2$ where
$I=[-d,d]$ for $d>0$ small. Fix $i=1,2$, and let $D=[-d,d]\times\{0\}$ be 
the local stable manifold. By minimality of the unstable foliation of $A$, 
if $N$ is large then $f(D)$ crosses $Q_1$ again in its upper half part entirely from left to right, defining a horizontal segment $D'$. The intervals 
$f^{-1}(D)$ and $f^{-1}(D')$ define vertical strips $V_0,V_1$ inside $Q_i$. 
Their images are horizontal strips $H_0,H_1$. 

By the Markov property,
the maximal invariant set associated to the isolating neighborhood
$G_i={\rm int}(V_0\cup V_1)$ is a horseshoe $K_i$
conjugate to the full shift on $\{0,1\}^\Z$. 
In both charts, $K_i=C_u\times C_s$ for the same Cantor sets
$C_u,C_s$.
The $2^n$ possible pasts of length $n$ give a cover of $C_s$ by
intervals of length $2d\lambda^{-n}$.

Write
\[
                G=G_1\cup G_2,\qquad B=\T^2\setminus G.
\]
Thus $K=K_1\cup K_2$ is the maximal invariant set in $G$.

Consider the {\em suspension space} 
$M=\mathbb T^2\times [0,1]$ with the identification $(x,1)\sim (f(x),0)$,
which is a three dimensional $C^\infty$ closed Riemannian manifold.
Recall $\Sigma=\T^2\times\{0\}$ is the basis of $M$.
Given a nonsingular flow $\flow=\{\flow^t\}_{t\in\R}$ on $M$, let $\tau:\Sigma\to (0,+\infty]$ be the first return time to $\Sigma$, with the convention that $\tau(x)=+\infty$
if $x$ does not return to $\Sigma$.

\section{Wilson plug with prescribed periodic circles}\label{sec:plug}

We use a three dimensional variant of the plug introduced by Wilson~\cite{Wilson}. A Wilson plug is a specific
modification of the vector field in a domain. We will refer
to the domain of the Wilson plug also as the plug.

On $M$, use coordinates $(x,z)$ where $x\in\T^2$ and 
$z\in [0,1)$ is the height. Firstly, we consider the unit speed flow,
generated by the vector field $\partial_z$. 
We construct finitely many Wilson plugs, each of them consisting
on a modification of the vector field $\partial_z$ on a small domain
disjoint from $\Sigma$, so that the new vector field becomes
more horizontal, and indeed horizontal in a set of circles, which become
periodic orbits. In this way, the transition time increases without adding singularities.

Trajectories entering the plug exactly below the newly created periodic circles
remain trapped inside the domain and never return to
$\Sigma$. All other trajectories rotate in opposite directions in the lower
and upper parts of the plug. The modification of the vector
field is symmetric in these parts, so that every trajectory that exits 
the plug has the same horizontal coordinates at entry and exit.

\subsection{Vector field inside a plug}\label{sub:vector}
\begin{figure}[htbp]
\centering
\begin{tikzpicture}[x=1cm,y=1cm,font=\small,line width=.5pt]
 \fill[black!15] (1.45,0) rectangle (1.85,3.30);
 \fill[black!15] (2.49,0) rectangle (2.89,3.30);
 \draw (0,0) rectangle (3.30,3.30);
 \draw (1.45,0)--(1.45,3.30) (1.85,0)--(1.85,3.30)
       (2.49,0)--(2.49,3.30) (2.89,0)--(2.89,3.30);
 \node at (1.65,2.98) {$V_0$};
 \node at (2.69,2.98) {$V_1$};
 \draw[->] (-.21,0)--(-.21,3.28) node[above] {$s$};
 \draw[->] (0,-.20)--(3.28,-.20) node[right] {$u$};
 \draw[densely dashed,line width=.35pt] (1.90,1.585) rectangle (2.44,1.94);
 \draw[rounded corners=1.45pt,line width=.32pt]
       (1.96,1.65) rectangle (2.38,1.869);
 \fill (2.17,1.65) circle (1.1pt);
 \node[below] at (2.17,1.585) {$x_0$};
 \node at (1.65,-.63) {Square $Q_i$};
 \draw[-latex,line width=1.45pt,preaction={draw=white,line width=2.9pt}]
       (2.44,1.76)--(4.96,1.76);
\begin{scope}[shift={(5.1,0)}]
\draw[rounded corners=23pt,fill=black!10] (0,.5) rectangle (4.8,3.29);
\draw[rounded corners=6pt,fill=white] (.60,1.10) rectangle (4.2,2.69);
\draw[rounded corners=14.5pt,line width=.85pt] (.30,.80) rectangle (4.5,2.99);
 \node[above,inner sep=.65pt] at (4.65,1.8) {$\gamma$};
\node[above,inner sep=.65pt] at (4.85,3.1) {$\mathcal A$};
\node[above,inner sep=.65pt] at (2.55,1.2) {{$\mathcal R$}};

 \draw[densely dashed] (2.23,.57) rectangle (2.57,1.03);
 \fill (2.4,.80) circle (1.7pt);
 \draw (2.4,.77)--(2.4,.25) node[below] {$x_0$};
 \node at (2.4,-.63) {Enlargement of $\mathcal A$};
 \end{scope}
\end{tikzpicture}
\caption{The annulus $\mathcal A$ lies in the gap between
$V_0$ and $V_1$. On the rectangle $\mathcal R$, it holds $\theta=\theta(u)$ and 
$v=s-s(x_0)$.}\label{fig:placement}
\end{figure}
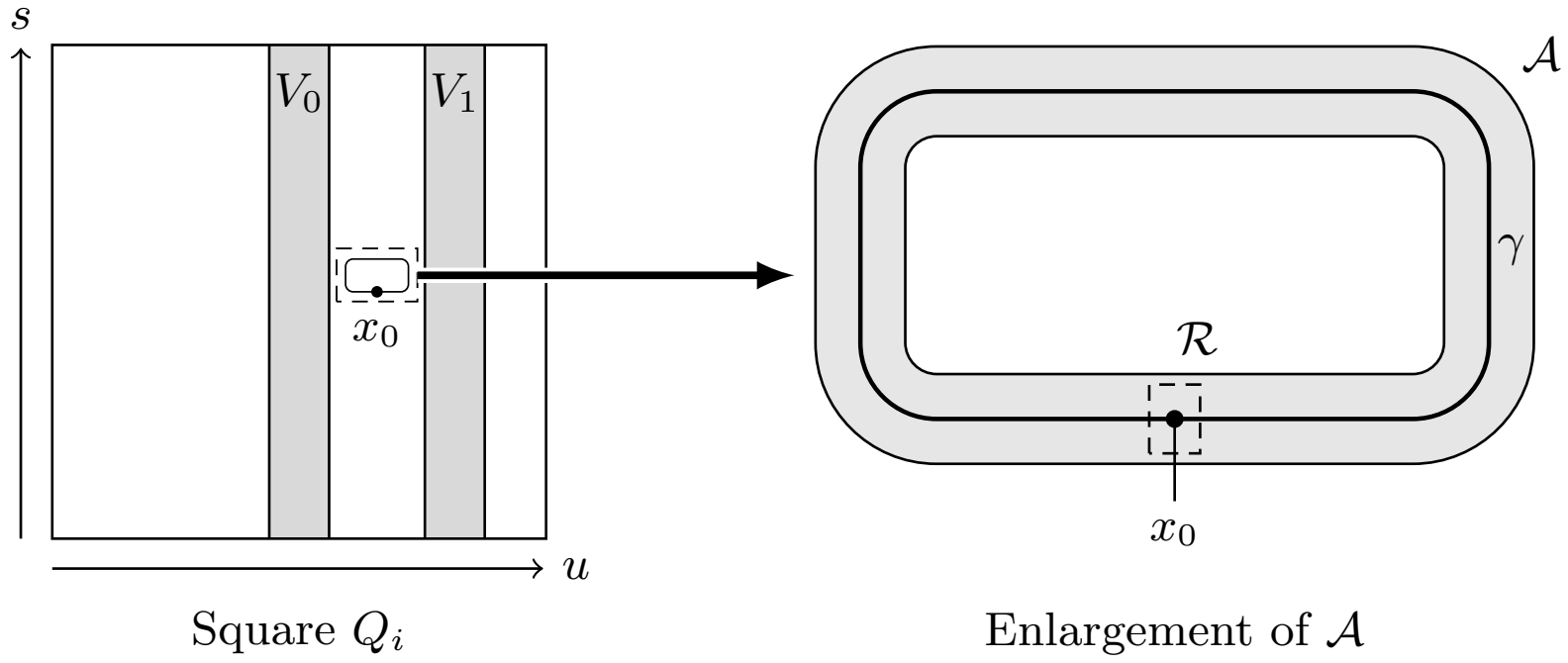

In the $(u,s)$ coordinates around $p_i$, take a smooth simple closed curve
$\gamma$ with a straight segment parallel to the $u$-axis through a point $x_0$,
as in Figure~\ref{fig:placement}. Parametrize this curve by $\theta\in\T=\R/\Z$.
Let $\mathcal A$ be a thin annular neighborhood of this curve, 
parametrized by $x=(\theta,v)$ where $\theta$ is the parameter
of the point on $\gamma$ nearest to $x$ and $v\in(-e,e)$ is the signed distance to it.
On a small open rectangle $\mathcal R$ centered at $x_0$ of height $<e/2$, the coordinate 
$\theta$ only depends on $u$; with a suitable choice of sign,
$v(x)=s(x)-s(x_0)$ for every $x \in \mathcal R$.

Given $z_0\in (0,1)$ and $\ell>0$ such that $[z_0-\ell,z_0+\ell]\subset(0,1)$,
we introduce a plug centered at height $z_0$. Its domain will be
$\mathcal A\times [z_0-\ell,z_0+\ell]$. Recall we will also use plug to 
refer to the domain.

Fix $0<c<\ell$ and a nonempty compact nowhere dense\footnote{$A$ is nowhere 
dense if ${\rm int}(\overline{A})=\emptyset$. For example, $C_s$ is nowhere
dense.} set $Z\subset[-e/2,e/2]$.
Choose a $C^\infty$ function $a_0:(-e,e)\to\left[0,\tfrac{1}{2}\right]$ with zero set
$Z$. To construct it, cover $(-e,e)\setminus Z$ by countably many open
intervals $U_j$, and for each $j$ take a smooth
bump function $b_j:(-e,e)\to[0,1]$ compactly supported in
$(-e,e)\setminus Z$ and equal to one on $U_j$.
Set $a_0=\sum_{j\ge1}\epsilon_j b_j$, where
$\epsilon_j>0$ is small enough so that $\|\epsilon_j b_j\|_{C^j}\le
2^{-j-2}$. The series converges uniformly together with all its
derivatives. 

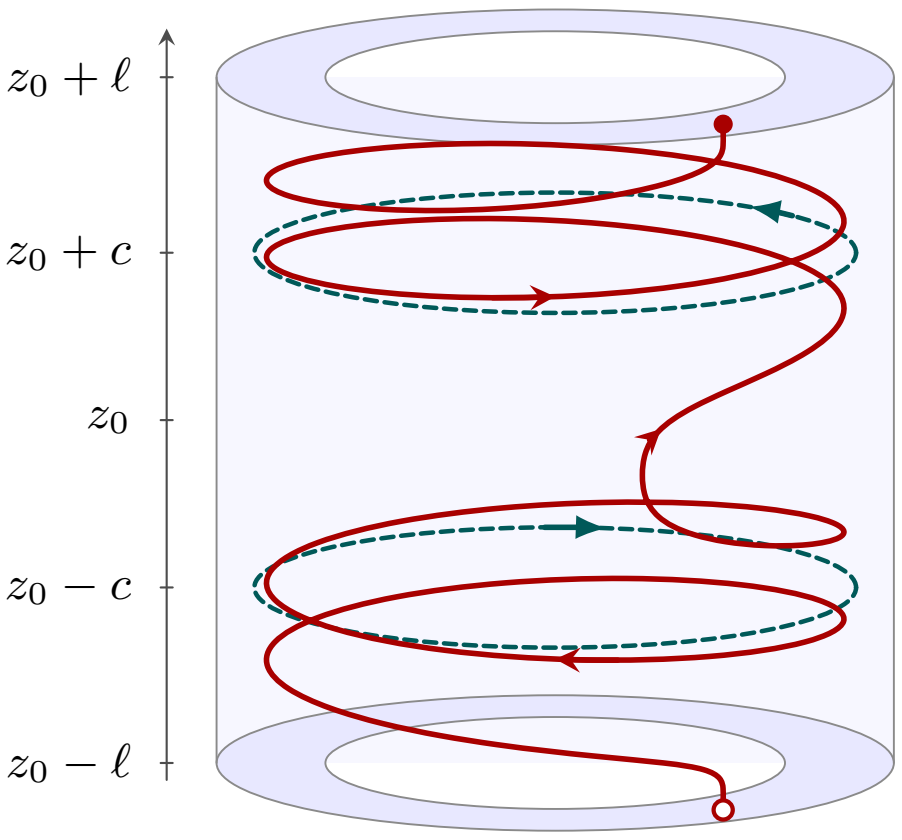
\begin{figure}[H]
\centering
\begin{tikzpicture}[x=1cm,y=1cm,font=\small,line cap=round,line join=round,
   plug rim/.style={draw=black!46,line width=.36pt},
   periodic/.style={draw=teal!70!black,dash pattern=on 2.3pt off 1.45pt,line width=.85pt},
   passage/.style={draw=red!66!black,line width=1.05pt}]
\fill[blue!3!white] (-2.24,-2.268) rectangle (2.24,2.268);
\foreach \h in {-2.268,2.268}{
  \path[plug rim,fill=blue!9!white,even odd rule]
     (0,\h) ellipse (2.24 and .448) (0,\h) ellipse (1.52 and .304);
}
\draw[plug rim] (-2.24,-2.268)--(-2.24,2.268) (2.24,-2.268)--(2.24,2.268);
\foreach \h/\startangle/\endangle in {-1.107/92/80,1.107/38/50}{
  \begin{scope}[shift={(0,\h)}]
    \draw[periodic] (0,0) ellipse (1.99 and .398);
    \draw[periodic,solid,->,>=latex,line width=1.05pt]
      ({1.99*cos(\startangle)},{.398*sin(\startangle)})
      arc[start angle=\startangle,end angle=\endangle,x radius=1.99,y radius=.398];
  \end{scope}
}
\draw[passage] (1.11101,-2.57872)
 .. controls (1.11101,-2.55510) and (1.11101,-2.53147) .. (1.11101,-2.50785)
 .. controls (1.11101,-2.48422) and (1.11170,-2.46050) .. (1.11020,-2.43709)
 .. controls (1.10870,-2.41368) and (1.10428,-2.39071) .. (1.08658,-2.36954)
 .. controls (1.06889,-2.34836) and (1.03811,-2.32905) .. (0.98103,-2.31226)
 .. controls (0.92395,-2.29547) and (0.83900,-2.28144) .. (0.71652,-2.26773)
 .. controls (0.59405,-2.25401) and (0.43642,-2.24016) .. (0.25039,-2.22145)
 .. controls (0.06436,-2.20275) and (-0.15297,-2.17940) .. (-0.39212,-2.14574)
 .. controls (-0.51170,-2.12891) and (-0.63643,-2.10947) .. (-0.76268,-2.08666)
 .. controls (-0.88893,-2.06385) and (-1.01671,-2.03766) .. (-1.14020,-2.00747)
 .. controls (-1.26368,-1.97728) and (-1.38285,-1.94308) .. (-1.48963,-1.90465)
 .. controls (-1.59641,-1.86623) and (-1.69074,-1.82356) .. (-1.76291,-1.77713)
 .. controls (-1.83507,-1.73070) and (-1.88494,-1.68049) .. (-1.90274,-1.62795)
 .. controls (-1.92054,-1.57541) and (-1.90607,-1.52054) .. (-1.85206,-1.46588)
 .. controls (-1.79806,-1.41122) and (-1.70430,-1.35679) .. (-1.56930,-1.30606)
 .. controls (-1.43430,-1.25533) and (-1.25791,-1.20836) .. (-1.04742,-1.16894)
 .. controls (-0.83692,-1.12952) and (-0.59234,-1.09773) .. (-0.33104,-1.07672)
 .. controls (-0.06974,-1.05571) and (0.20802,-1.04556) .. (0.47655,-1.04758)
 .. controls (0.74509,-1.04961) and (1.00393,-1.06385) .. (1.22453,-1.08890)
 .. controls (1.44512,-1.11394) and (1.62689,-1.14976) .. (1.74650,-1.19198)
 .. controls (1.86611,-1.23421) and (1.92310,-1.28274) .. (1.90741,-1.33109)
 .. controls (1.89171,-1.37944) and (1.80320,-1.42747) .. (1.64972,-1.46826)
 .. controls (1.49624,-1.50906) and (1.27809,-1.54249) .. (1.01989,-1.56329)
 .. controls (0.76169,-1.58409) and (0.46419,-1.59219) .. (0.16138,-1.58551)
 .. controls (-0.14143,-1.57883) and (-0.45049,-1.55735) .. (-0.72947,-1.52248)
 .. controls (-1.00845,-1.48761) and (-1.25587,-1.43956) .. (-1.44749,-1.38323)
 .. controls (-1.63911,-1.32690) and (-1.77524,-1.26238) .. (-1.84746,-1.19551)
 .. controls (-1.91969,-1.12865) and (-1.92819,-1.05952) .. (-1.87808,-0.99358)
 .. controls (-1.82796,-0.92763) and (-1.71914,-0.86493) .. (-1.56915,-0.80989)
 .. controls (-1.41915,-0.75485) and (-1.22931,-0.70753) .. (-1.01979,-0.66926)
 .. controls (-0.81027,-0.63098) and (-0.58137,-0.60178) .. (-0.35253,-0.58138)
 .. controls (-0.12369,-0.56097) and (0.10493,-0.54930) .. (0.31891,-0.54474)
 .. controls (0.53288,-0.54017) and (0.73220,-0.54266) .. (0.90868,-0.54994)
 .. controls (1.08515,-0.55722) and (1.23888,-0.56925) .. (1.36734,-0.58378)
 .. controls (1.49580,-0.59831) and (1.59912,-0.61532) .. (1.67890,-0.63292)
 .. controls (1.75869,-0.65053) and (1.81506,-0.66873) .. (1.85198,-0.68618)
 .. controls (1.92582,-0.72110) and (1.92229,-0.75261) .. (1.88005,-0.77613)
 .. controls (1.83781,-0.79965) and (1.75767,-0.81543) .. (1.66831,-0.82387)
 .. controls (1.57896,-0.83230) and (1.48024,-0.83356) .. (1.38697,-0.82963)
 .. controls (1.29369,-0.82571) and (1.20552,-0.81668) .. (1.12762,-0.80445)
 .. controls (1.04972,-0.79222) and (0.98183,-0.77680) .. (0.92420,-0.75955)
 .. controls (0.80893,-0.72505) and (0.73458,-0.68353) .. (0.68527,-0.64007)
 .. controls (0.63597,-0.59661) and (0.61081,-0.55095) .. (0.59600,-0.50468)
 .. controls (0.58119,-0.45840) and (0.57654,-0.41143) .. (0.57654,-0.36418)
 .. controls (0.57654,-0.31693) and (0.58119,-0.26940) .. (0.59600,-0.22118)
 .. controls (0.61081,-0.17295) and (0.63597,-0.12411) .. (0.68527,-0.07307)
 .. controls (0.73458,-0.02203) and (0.80893,0.03095) .. (0.92420,0.09095)
 .. controls (0.98183,0.12095) and (1.04972,0.15278) .. (1.12762,0.18780)
 .. controls (1.20552,0.22282) and (1.29369,0.26104) .. (1.38697,0.30437)
 .. controls (1.48024,0.34769) and (1.57896,0.39620) .. (1.66831,0.45188)
 .. controls (1.75767,0.50757) and (1.83781,0.57060) .. (1.88005,0.64137)
 .. controls (1.92229,0.71214) and (1.92582,0.79090) .. (1.85198,0.87307)
 .. controls (1.81506,0.91415) and (1.75869,0.95597) .. (1.67890,0.99720)
 .. controls (1.59912,1.03843) and (1.49580,1.07906) .. (1.36734,1.11722)
 .. controls (1.23888,1.15537) and (1.08515,1.19103) .. (0.90868,1.22194)
 .. controls (0.73220,1.25284) and (0.53288,1.27895) .. (0.31891,1.29801)
 .. controls (0.10493,1.31707) and (-0.12369,1.32903) .. (-0.35253,1.33225)
 .. controls (-0.58137,1.33547) and (-0.81027,1.32989) .. (-1.01979,1.31524)
 .. controls (-1.22931,1.30060) and (-1.41915,1.27690) .. (-1.56915,1.24548)
 .. controls (-1.71914,1.21407) and (-1.82796,1.17499) .. (-1.87808,1.13267)
 .. controls (-1.92819,1.09036) and (-1.91969,1.04485) .. (-1.84746,1.00161)
 .. controls (-1.77524,0.95837) and (-1.63911,0.91748) .. (-1.44749,0.88477)
 .. controls (-1.25587,0.85207) and (-1.00845,0.82764) .. (-0.72947,0.81639)
 .. controls (-0.45049,0.80515) and (-0.14143,0.80729) .. (0.16138,0.82424)
 .. controls (0.46419,0.84119) and (0.76169,0.87291) .. (1.01989,0.91733)
 .. controls (1.27809,0.96176) and (1.49624,1.01882) .. (1.64972,1.08324)
 .. controls (1.80320,1.14766) and (1.89171,1.21931) .. (1.90741,1.29128)
 .. controls (1.92310,1.36326) and (1.86611,1.43542) .. (1.74650,1.50127)
 .. controls (1.62689,1.56711) and (1.44512,1.62656) .. (1.22453,1.67523)
 .. controls (1.00393,1.72390) and (0.74509,1.76177) .. (0.47655,1.78742)
 .. controls (0.20802,1.81307) and (-0.06974,1.82654) .. (-0.33104,1.82916)
 .. controls (-0.59234,1.83177) and (-0.83692,1.82361) .. (-1.04742,1.80781)
 .. controls (-1.25791,1.79202) and (-1.43430,1.76867) .. (-1.56930,1.74156)
 .. controls (-1.70430,1.71446) and (-1.79806,1.68366) .. (-1.85206,1.65262)
 .. controls (-1.90607,1.62158) and (-1.92054,1.59034) .. (-1.90274,1.56142)
 .. controls (-1.88494,1.53251) and (-1.83507,1.50593) .. (-1.76291,1.48312)
 .. controls (-1.69074,1.46031) and (-1.59641,1.44127) .. (-1.48963,1.42647)
 .. controls (-1.38285,1.41167) and (-1.26368,1.40110) .. (-1.14020,1.39453)
 .. controls (-1.01671,1.38797) and (-0.88893,1.38540) .. (-0.76268,1.38621)
 .. controls (-0.63643,1.38703) and (-0.51170,1.39122) .. (-0.39212,1.39801)
 .. controls (-0.15297,1.41160) and (0.06436,1.43550) .. (0.25039,1.46405)
 .. controls (0.43642,1.49259) and (0.59405,1.52599) .. (0.71652,1.55952)
 .. controls (0.83900,1.59306) and (0.92395,1.62628) .. (0.98103,1.65674)
 .. controls (1.03811,1.68720) and (1.06889,1.71514) .. (1.08658,1.74121)
 .. controls (1.10428,1.76729) and (1.10870,1.79157) .. (1.11020,1.81541)
 .. controls (1.11170,1.83925) and (1.11101,1.86278) .. (1.11101,1.88640)
 .. controls (1.11101,1.91003) and (1.11101,1.93365) .. (1.11101,1.95728);
\draw[passage,->,>=stealth] (0.41364,-1.58773)
 .. controls (0.27777,-1.58836) and (0.13888,-1.58599) .. (-0.00000,-1.58059);
\draw[passage,->,>=stealth] (0.63692,-0.13334)
 .. controls (0.65283,-0.10881) and (0.67322,-0.08393) .. (0.70005,-0.05842);
\draw[passage,->,>=stealth] (-0.41318,0.80944)
 .. controls (-0.27779,0.80884) and (-0.13888,0.81119) .. (-0.00000,0.81659);
\draw[draw=red!66!black,fill=white,line width=.8pt] (1.11101,-2.57872) circle (1.8pt);
\fill[red!66!black] (1.11101,1.95728) circle (1.8pt);
\draw[->,>=stealth,black!70] (-2.57,-2.38)--(-2.57,2.59);
\foreach \h/\level in {-2.268/{z_0-\ell},-1.107/{z_0-c},0/{z_0},1.107/{z_0+c},2.268/{z_0+\ell}}
  \draw[black!70] (-2.61,\h)--(-2.53,\h) node[pos=0,left=2pt,text=black] {$\level$};
\end{tikzpicture}
\caption{The dashed horizontal
circles at $z=z_0\pm c$ are horizontal periodic orbits for some
$v\in Z$.
The solid curve is a typical trajectory crossing the plug: it winds in opposite
directions near periodic circles and exits the plug directly above its entry.}
\label{fig:orbit}
\end{figure}

Take a $C^\infty$ bump function $\chi(v,z)$ such that:
\begin{enumerate}[$\circ$]
\item $\chi$ is even around $z_0$, i.e. $\chi(v,z_0-h)=\chi(v,z_0+h)$,
\item $\chi$ is compactly supported in $(-e,e)\times(z_0-\ell,z_0+\ell)$,
\item $\chi=1$ near $\left[-\tfrac{e}{2},\tfrac{e}{2}\right]\times\{z_0-c,z_0+c\}$.
\end{enumerate}
We adapt the Wilson plug considered by Hurder and Rechtman
\cite{HR}*{Section~2}, choosing the coefficients to
prescribe the trapping circles and control the passage time, as follows:
\begin{align}
 g(v,z)&=1-\chi(v,z)+\chi(v,z)\left(a_0(v)+\left[(z-z_0)^2-c^2\right]^2\right),
                      \label{eq:g}\\
 X&=g(v,z)\,\partial_z+(z-z_0)\chi(v,z)\,\partial_\theta.\label{eq:X}
\end{align}
We have $0\le g\le1$. 
If $\chi=0$ then $g=1$ and $X=\partial_z$; in particular $X$ is vertical near the bottom and top boundaries 
of the plug. The only zeros of $g$ occur at $(v,z)\in Z\times\{z_0-c,z_0+c\}$.
At these points, the angular velocity is $\pm c$, hence $X$ never vanishes.
Figure~\ref{fig:orbit} depicts a typical trajectory crossing the plug and passing near two circles $(v,z_0\pm c)$ for some $v\in Z$.

The next proposition gives a more precise description of the trajectories 
crossing the plug.
Let $\mathcal A^*=\{(\theta,v)\in\mathcal A:v\notin Z\}$.

\begin{lemma}\label{lem:plug}
The following properties holds.
\begin{enumerate}[{\rm (1)}]
\item[{\rm (1)}] For each $z\in[z_0-\ell,z_0+\ell]$, the flow displacement to height $z$
defines a diffeomorphism
$\mathscr{H}_z:\mathcal A^*\times\{z_0-\ell\}\to
\mathcal A^*\times\{z\}$.
Also, $\mathscr{H}_{z_0+\ell}(x,z_0-\ell)=(x,z_0+\ell)$.
\item[{\rm (2)}] {\sc Trapped trajectories:} If $v\in Z$, the trajectory entering the plug at $(\theta,v,z_0-\ell)$ is forward asymptotic to the periodic circle
associated to $(v,z_0-c)$, and the trajectory of $(\theta,v,z)$ for $z\in (z_0-c,z_0+c)$ is backward/forward asymptotic to the periodic circle
associated to $(v,z_0\mp c)$ respectively. 
\item[{\rm (3)}] {\sc Transition time:} There is $c_1>0$ such that
the time the trajectory entering the plug at $(\theta,v,z_0-\ell)$ spends inside the plug is at least $c_1/d(v,Z)$.
\end{enumerate}
\end{lemma}

\begin{proof} For simplicity of notation, we assume $z_0=0$.

\medskip
\noindent
(1) The variable $v$ is constant along trajectories.
If $v\notin Z$, then $g(v,\cdot)$ has a positive
minimum, and so $X$ has a positive vertical component bounded away from zero,
implying that the trajectory exists the plug in finite time.
Hence $\mathscr{H}_z$ is well-defined. 
By equation \eqref{eq:X}, $\dot z=g(v,z)$ and $\dot\theta=z\chi(v,z)$.
Dividing one by the other gives that the angular displacement from $-\ell$ to $z$ is
\begin{equation}\label{eq:twist}
                  \alpha_z(v)=\int_{-\ell}^z
                         \frac{r\chi(v,r)}{g(v,r)}\,dr.
\end{equation}
Thus $\mathscr{H}_z(\theta,v,z_0-\ell)=(\theta+\alpha_z(v),v,z)$ is a diffeomorphism.
Since the integrand in \eqref{eq:twist} is odd, we also get that
$\mathscr{H}_{\ell}(x,-\ell)=(x,\ell)$.

\medskip
\noindent
(2) If $v\in Z$, the trajectory enters the plug and belongs to the cylinder 
$\T\times\{v\}\times[-\ell,-c]$. In this cylinder, the top boundary 
is a periodic circle. All other points  have a positive component of $\partial_z$ in the vector field, hence they are asymptotic
to the periodic circle.

\medskip
\noindent
(3) Since $|\dot\theta|=|z|\chi(v,z)<1$, the passage
time $T(v)$ is at least the absolute angular displacement on any part
of the trajectory. We count this displacement near $z=-c$.
Let $D=\dist(v,Z)>0$ and $I=[-c-D,-c+D]$. In this domain,
$\chi=1$ and $-z\ge c/2$, so the rotation has constant negative sign.
Since $a_0$ is nonnegative, $a_0'=0$ on $Z$, hence 
$a_0(v)\le C_0D^2$ for some constant $C_0>0$. By equation \eqref{eq:g},
on $I$ it holds
$$
g(v,z)=a_0(v)+(z-c)^2(z+c)^2\le C(D^2+(z+c)^2)
$$
where $C=\max\{C_0,5c^2\}$.
Therefore
$$
 T(v)\ge\int_{I}\frac{-z}{g(v,z)}\,dz
\ge \frac{c}{2C}\int_{-D}^{D}\frac{dr}{D^2+r^2}
\geq \frac{c}{2CD},
$$
which concludes the proof.
\end{proof}

\section{The example}\label{sec:placement}

Recall the sets introduced in Section \ref{sec:preliminaries}.
The idea is to construct finitely many plugs that increase the return
time of a point that visits $G$ for many successive iterates. A point 
of this type is some $x\in B$ such that $f^{-n}(x),\ldots,f^{-1}(x)\in G$ for some $n$.
In this case, $f^{-n}(x),\ldots,f^{-1}(x)$ all belong to a same $G_i$ and
$x\in E_i:=Q_i\cap B$. Therefore, we only need to add plugs above $E_1,E_2$, which 
are compact sets disjoint from $K$. By the hyperbolicity
of $f$,
\begin{equation}\label{eq:stable}
                    \dist(s(x),C_s)\le 2d\lambda^{-n}.
\end{equation}

For each $x\in E_i$, take an annulus $\mathcal A_{x}$
as in Section \ref{sub:vector}, disjoint from $K$, and the respective small rectangle $\mathcal{R}_x$ in which 
$v = s-s(x)$. By compactness, there is a finite cover $\mathscr{R} = \{ \mathcal{R}_{x_1}, \ldots, \mathcal{R}_{x_N}\}$ of $E_1 \cup E_2$. Let $Z_i =(C_s-s(x_i)) \cap [-e/2,e/2]$, a set in the $v$-direction of the annulus coordinates of $\mathcal A_{x_i}$, see Section \ref{sub:vector}.

\medskip
\noindent
{\sc Modification $\#1$ (plugs above $E_1\cap E_2$):} If $Z_i=\emptyset$, add no plug.
If $Z_i\not=\emptyset$, add one plug with $Z=Z_i$ at height $z_i$, so that all plugs 
are disjoint and $\bigcup_{Z_i\neq\emptyset}[z_i-\ell,z_i+\ell]\neq [0,1]$. 

\medskip
The plug above $\mathcal A_{x_i}$ blocks the points with 
$v(x) \in C_s-s(x_i)$, meaning that their forward trajectories are asymptotic to a periodic
orbit inside the plug and do not return to $\Sigma$. By construction,
no point of $K$ is blocked.

More specifically, let $P_i\subset\Sigma$ be the set of points blocked by 
the plug above $\mathcal A_{x_i}$ (if there is no plug, $P_i=\emptyset$). 
Each $P_i$ equals, in the annular coordinates of $\mathcal A_{x_i}$,
the product of $Z_i$ and a circle, hence it is a compact nowhere dense set disjoint from $K$.
The same happens to the union $P=\bigcup_i P_i$, which is the blocked set: $x\in \Sigma$ returns to 
$\Sigma$ iff $x\notin P$; in this case, $\flow^{\tau(x)}(x)=f(x)$. 

The next lemma is a directly consequence of Lemma~\ref{lem:plug}(3).

\begin{lemma}\label{prop:return-time}
Assume modification \#1. If $n$ is large, then for every $x\in \mathscr{R}$ with $f^{-n}(x),\ldots,f^{-1}(x)\in G$
it holds $\tau(x)\ge \tfrac{c_1}{2d}\lambda^n$.
\end{lemma}

\begin{proof}
We just need $n$ large enough for $2d\lambda^{-n}<e/4$. Take
$x\in \mathcal R_{x_i}$.
We show there is a plug above $\mathcal A_{x_i}$. Let $s_*\in C_s$ be the nearest point to $s(x)$. Using
(\ref{eq:stable}), that $\mathcal R_{x_i}$ is
centered at $x_i$ with height $<e/2$ and $v=s -s(x_i)$
on $\mathcal{R}_{x_i}$, we obtain that 
$\abs{s_*-s(x_i)}\le \abs{s_*-s(x)}+|s(x)-s(x_i)| \le  2d\lambda^{-n}+\abs{v(x)}<e/2$.
Thus there is a plug above $\mathcal A_{x_i}$. 
If $x\in P_i$ the result is obvious. Otherwise, by Lemma~\ref{lem:plug}(3) and (\ref{eq:stable}), we conclude 
that
$\tau(x)\geq \tfrac{c_1}{2d}\lambda^n$.
\end{proof}

Fix $H>\tfrac{\log\lambda}{\log 2}$ and $n_0\geq 1$ so that $\tfrac{c_1}{2d}\lambda^{n}\geq H(n+1)$ for all $n\geq n_0$.
We make one more modification on the
field, preserving the return map to $\Sigma$. We continue
to denote the return time by $\tau$.
Let $I=[z_0-\varepsilon,z_0+\varepsilon]\subset(0,1)$ be a closed interval disjoint from
$\bigcup_{Z_i\neq\emptyset}[z_i-\ell,z_i+\ell]$, and take a $C^\infty$ bump function $\eta$ supported
on $I$ such that $\eta(z_0)>0$ and $\int_0^1\eta(z)dz=1$.
Let $\xi$ be another $C^\infty$ bump function compactly supported on $\Sigma\setminus K$
and equal to 1 on $B$.

\medskip
\noindent
{\sc Modification $\#2$ (slow down on $B\times I$):}
On $\Sigma\times I$, put
\[
       X=\big[1+H(n_0+1)\xi(x)\eta(z)\big]^{-1}\partial_z.
\]

\medskip
This modification does not affect modification \#1, and no change of the flow is made above $K$,
hence $\tau=1$ on $K$ and $\tau\geq 1$ everywhere. Also, it does not introduce fixed points,
hence $X$ is nonsingular.

\begin{proposition}\label{prop:return-time}
Assume modifications \#1 and \#2. If $x\in \mathscr{R}$ with $f^{-n}(x),\ldots,$ $f^{-1}(x)\in G$,
then $\tau(x)\ge H(n+1)$.
\end{proposition}

\begin{proof}
If $n\geq n_0$, then by Lemma \ref{prop:return-time} we have $\tau(x)\geq \tfrac{c_1}{2d}\lambda^{n}\geq H(n+1)$.
Otherwise, $\tau(x)\geq H(n_0+1)> H(n+1)$.
\end{proof}

\section{Proof of Theorem \ref{thm:main}}

Modifications \#1 and \#2 are $C^\infty$ and do not introduce fixed points, hence $X$ is $C^\infty$ 
and nonsingular. Let $\flow$ be the flow generated by $X$. 

\begin{proposition}\label{prop:trans}
The flow $\flow$ is transitive.
\end{proposition}

\begin{proof}
Write $\vf^{[0,\tau(x)]}(x)=\{\flow^t(x):0\leq t\leq \tau(x)\}$ for the orbit segment from $x$ to $\flow^{\tau(x)}(x)$.
The union of these segments for $x\in\Sigma\setminus P$ is
dense in $M$. We prove that, for each $z\in [0,1]$, this latter set is dense in $\Sigma\times\{z\}$.
To see this, let $x=(\overline{x},0)\in \Sigma\setminus P$, and let $(\widetilde x,z)$ be the intersection of 
$\vf^{[0,\tau(x)]}(x)$
and $\Sigma\times\{z\}$. We have two cases:
\begin{enumerate}[$\circ$]
\item $(\widetilde x,z)$ does not belong to a plug, hence $\widetilde x=\overline{x}$ and there is a neighborhood
$U\ni \overline{x}$ such that for $y=(\overline y,0)$ it holds 
$$
\vf^{[0,\tau(y)]}(y)\cap \left(\Sigma\times\{z\}\right)=\{(\overline y,z)\},\ \forall\, \overline{y}\in U.
$$
\item $(\widetilde x,z)$ belong to the plug above $\mathcal A_{x_i}$, hence there is a neighborhood
$U\ni \overline{x}$ such that for $y=(\overline y,0)$ it holds
$$
\vf^{[0,\tau(y)]}(y)\cap \left(\Sigma\times\{z\}\right)=\mathscr{H}_{z}(\overline{y},z_i-\ell),\ \forall\, \overline{y}\in U.
$$
\end{enumerate}
Thus, locally the holonomy under the flow from height $0$ to height $z$ is either the identity or $\mathscr{H}_z$.
By Lemma \ref{lem:plug}(1), this map is a diffeomorphism and,
since $\Sigma\setminus P$ is dense in $\Sigma$, the same happens to its image.

Let $U,V$ be arbitrary nonempty open sets in $M$. By the previous paragraph, 
there are nonempty open sets $U_0,V_0\subset \Sigma\setminus P$ and 
$a,b\ge0$ such that $\flow^a(U_0)\subset U$ and $\flow^b(V_0)\subset V$.
Since $f$ is transitive, there is $n>a$ such that $U_0\cap f^{-n}(V_0)\neq\emptyset$.
Since $\bigcup_{i=0}^{n-1}f^{-i}(P)$ is nowhere
dense, there is $x_0$ in the complement $U_0\cap f^{-n}(V_0))\setminus\left(\bigcup_{i=0}^{n-1}f^{-i}(P)\right)$.
Hence $T=\sum_{i=0}^{n-1}\tau(f^i(x))\in [n,+\infty)$ and $x=\flow^a(x_0)\in U$ satisfies
\[
\flow^{T+b-a}(x)=\flow^{T+b}(x_0)=\flow^b(f^n(x_0))\in \flow^b(V_0)\subset V.
\]
Since $T\geq n>a$, the proof is complete.
\end{proof}

Let $\Sigma^*=\Sigma\setminus\bigcup_{n\in\Z}f^n(P)$ and $M^*=\flow^{\R}(\Sigma^*)$
its flow saturation. Then $M^*$ is the set of points whose orbit visits $\Sigma$ infinitely often in future and past.
The following lemma relates $\flow$-invariant and $f$-invariant probability measures.

\begin{lemma}\label{lem:induce}
If $\mu$ is an ergodic $\flow$-invariant probability measure, then exactly one the following
conditions hold:
\begin{enumerate}[i.]
\item[{\rm (i)}] $\mu$ is carried by a horizontal periodic orbit inside a plug.
\item[{\rm (ii)}] $\mu(M^*)=1$ and $\mu$ induces an ergodic $f$-invariant probability measure $\nu$ 
carried by $\Sigma^*$ and with $\int_{\Sigma^*}\tau\,d\nu<\infty$.
\end{enumerate}
\end{lemma}

The measure $\nu$ is sometimes called the {\em induced measure} of $\mu$.

\begin{proof}
If the first case occurs, there is nothing to do. 
So suppose that $\mu$ gives zero mass to the periodic horizontal circles. Outside them,
$X$ has a positive component $\partial_z$, meaning that all other orbits
go up in the $z$ direction.
Since trajectories satisfying Lemma \ref{lem:plug}(2) are not recurrent, if $x$ is typical for $\mu$, then
$y=\flow^t(x)\in \Sigma$ for some $t>0$. Taking $0<\ve<\inf(\tau)$ small
and observing that $\mu(\Sigma\times[0,\ve])>0$, by recurrence 
$\mu$-a.e. point returns to this set infinitely often in the future and past, 
hence it crosses $\Sigma$ infinitely often in the future and past. Altogether,
we get that $\mu(M^*)=1$.

The space $M^*$ is identified with the suspension space 
$\{(x,t):x\in\Sigma^*,0\leq t<\tau(x)\}$. Since $1\leq \tau<\infty$ on $\Sigma^*$, 
we can project $\mu$ to an ergodic $f$-invariant probability measure
$\nu$ on $\Sigma^*$ such that $\int_{\Sigma^*}\tau\,d\nu<\infty$ and
\[
          \mu=\frac{1}{\int_{\Sigma^*}\tau\,d\nu}\int_{\Sigma^*}\left(\int_0^{\tau(x)}dt\right)d\nu(x).
\]
See e.g. \cite{IJT}*{Section~2.4}.
\end{proof}

The final step is to
identify the MMEs of $\flow$. Let $\Ki i$ be the suspension of $K_i$ in $M$. 
We show that each $\Ki i$ supports a unique measure  with entropy $\log 2$, and that every other $\flow$-invariant
measure has entropy smaller than $\log 2$, the reason being that a typical point outside $\Ki 1\cup \Ki2$
has a long return time to $\Sigma$.

\begin{proposition}\label{prop:entropy}
Each $\Ki i$ supports a unique $\flow$-invariant probability measure of entropy
$\log 2$, equal to the suspension of the MME on $K_i$.
Every ergodic $\flow$-invariant probability measure $\mu$ with
$\mu(\Ki1\cup\Ki2)=0$ satisfies
\[
               h_\mu(\flow)\le\frac{\log\lambda}{H}<\log 2.
\]

\end{proposition}

\begin{proof}
The first part is obvious since $\tau=1$ on $K_1\cup K_2$. Let $\mu$ be ergodic $\flow$-invariant with
$\mu(\Ki1\cup\Ki2)=0$. If Lemma \ref{lem:induce}(i) holds, then $\mu$ has zero entropy. We
assume Lemma \ref{lem:induce}(ii) holds, and let $\nu$ be the induced measure. 
By the Abramov formula,
\begin{equation}\label{eq:abramov}
                   h_\mu(\flow)=\frac{h_\nu(f)}{\int_\Sigma\tau\,d\nu}\cdot
\end{equation}

Since $G$ is isolating for $K_1\cup K_2$, we have $\nu(B)>0$.
Let $x\in B$ be Birkhoff generic for both $\tau$
and ${1}_B$ with respect to $\nu$, and let
$0=n_0<n_1<\cdots$ be the returns to $B$ under $f$. For $n=n_j-n_{j-1}-1$,
the point $f^{n_j}(x)$ satisfies Proposition~\ref{prop:return-time}, hence 
$\tau(f^{n_j}(x))\ge H(n_j-n_{j-1})$. Since $\tau(x)\ge H$, summing over $j$ gives that
the $(n_k+1)$-th Birkhoff sum satisfies
\[
   \tau_{n_k+1}(x)\ge \tau(x)+\sum_{j=1}^k\tau(f^{n_j}(x))
                 \ge H(n_k+1).
\]
Hence the Birhkoff average $\overline{\tau}(x)\geq H$. 
By the Birkhoff ergodic theorem, 
$\int_{\Sigma}\tau\,d\nu\ge H$. Since $h_\nu(f)\le\htop(f)=\log\lambda$, 
\eqref{eq:abramov} implies that
$$
h_\mu(\flow)=\frac{h_\nu(f)}{\int_\Sigma\tau\,d\nu}\leq \frac{\log\lambda}{H}<\log 2.
$$
The proof is complete.
\end{proof}

Therefore, $\flow$ has exactly two MMEs. Given $n\geq 3$,
the same proof can be made to construct an example with exactly $n$ MMEs.

\bibliographystyle{amsra}
\bibliography{Janeiro_Lima_two_MMEs}

\end{document}